\documentclass[11pt,a4paper]{article}
\usepackage{needspace}
\usepackage[T1]{fontenc}
\usepackage{lmodern}
\usepackage[margin=25mm]{geometry}
\usepackage{amsmath,amssymb,amsthm,booktabs,tikz}
\usepackage[noblocks]{authblk}
\usepackage{microtype}
\newif\ifreview
\reviewfalse
\ifreview
  \usepackage{lineno}
  \modulolinenumbers[5]
\fi
\usepackage[font=small,labelfont=bf,labelsep=period]{caption}
\usepackage[hidelinks]{hyperref}
\hypersetup{
 pdftitle={The maximum Wiener index of 4-connected triangulations},
 pdfauthor={Hanlin Chen and Yuwan Zhang},
 pdfkeywords={Wiener index, Triangulation, Connectivity,average distance}}
\newtheorem{theorem}{Theorem}[section]
\newtheorem{lemma}[theorem]{Lemma}
\theoremstyle{definition}
\newtheorem{definition}[theorem]{Definition}
\theoremstyle{plain}
\newtheorem{claim}{Claim}
\newcommand{\ind}[1]{\mathbb{I}_{\{#1\}}}
\newcommand{\floor}[1]{\left\lfloor#1\right\rfloor}
\newcommand{\ceil}[1]{\left\lceil#1\right\rceil}
\allowdisplaybreaks[1]

\title{\LARGE\bfseries The maximum Wiener index of 4-connected triangulations}
\author[a]{{\large\bfseries Hanlin Chen}\thanks{Email: \texttt{hlchen@ccsu.edu.cn}.}}
\author[b]{\large\bfseries Yuwan Zhang\thanks{Email: \texttt{yuwanzhang2000@163.com}.}}
\affil[a]{\normalsize\emph{School of Mathematics, Changsha University, Changsha 410022, China}}
\affil[b]{\normalsize\emph{Center for Combinatorics, LPMC, Nankai University, Tianjin 300071, China}}
\date{}

\begin{document}
\maketitle
\ifreview\linenumbers\fi
\vspace{-1.3em}

\begin{abstract}
The Wiener index of a connected graph is the sum of the distances
between all unordered pairs of vertices. We prove that the maximum
Wiener index of a 4-connected triangulation of order $n\ge6$ is
$\frac{n(n+2)(n+4)}{24}-2$ for even $n$ and
$\floor{\frac{n(n+1)(n+5)}{24}}-1$ for odd $n$. This confirms a
conjecture of Czabarka, Dankelmann, Olsen and Sz\'ekely. For
$6\le n\le9$, every such triangulation attains the bound. For each
$n\ge10$, the extremal graph is unique up to isomorphism.
\end{abstract}

\section{Introduction}

All graphs in this paper are finite and simple. The \emph{Wiener index}
of a connected graph $G$ of order $n\ge2$ is
\[
 W(G)=\sum_{\{u,v\}\subseteq V(G)}d_G(u,v),
\]
where $d_G(u,v)$ is the length of a shortest path joining $u$ and $v$.
The average distance in $G$ is ${2W(G)}/{n(n-1)}$. Thus the two parameters have the same extremal graphs for a given order.

Wiener~\cite{wiener} introduced this index in his study of the boiling
points of paraffins. The same distance sum occurs in the study of
branched polymers~\cite{polymer} and in the minimum routing cost
spanning tree problem~\cite{routing}. For surveys on the Wiener index,
see~\cite{trees,aspects,topics}.

The path $P_n$ uniquely maximizes the Wiener index among connected graphs
of order $n$. Indeed, passing to a spanning tree cannot decrease any
distance and increases the distance between the ends of each omitted
edge. The extremal result for trees~\cite{trees} therefore gives
\begin{equation*}
	W(G)\le W(P_n)=\sum_{i=1}^{n-1}i(n-i)=\frac{n^3-n}{6}.
\end{equation*}
Many restrictions on the graph lead to stronger bounds. These include
conditions on the degrees~\cite{da,de,fish,muk}, the radius~\cite{cambie,radius},
the size of a largest $k$-packing~\cite{packing} and the lengths of short
cycles~\cite{ad}. Sharp bounds are known for maximal $k$-degenerate
graphs~\cite{bc} and for connected cubic graphs~\cite{cubic}.

Connectivity has a particularly strong effect on the leading term.
Dankelmann, Mukwembi and Swart studied average distance under assumptions
on edge-connectivity~\cite{edgeI,edgeII} and vertex-connectivity~\cite{dms}.
For example, the average distance in a 3-edge-connected graph of order $n$
is at most $\tfrac{n}{6}+24$, and even for 4-edge-connected graphs the coefficient
$\tfrac{1}{6}$ is best possible~\cite{edgeII}.

Since $P_n$ is planar, planarity alone does not improve the bound for
connected graphs. A natural restriction is to require that the graph
be maximal planar. A \emph{triangulation} is a plane graph in which
every face is bounded by a triangle. A planar graph on at least four
vertices is maximal planar if and only if it admits such an embedding.
We regard triangulations as embedded on the sphere.

An important special case is that of Apollonian networks. Starting
with a triangle, repeatedly insert a vertex in a triangular face and
join it to the three vertices of that face. Che and Collins~\cite{che}
obtained a sharp upper bound for the Wiener index of the resulting
graphs. Ghosh, Gy\H ori, Paulos, Salia and Zamora~\cite{ghosh} proved
that the same bound holds for all maximal planar graphs.

\begin{theorem}[{\cite[Theorem~1.3]{ghosh}}]\label{thm:ghosh}
Let $G$ be a maximal planar graph of order $n\ge6$. Then
\[
 W(G)\le\floor{\frac{n^3+3n^2}{18}}.
\]
For $n\ge9$, the extremal graph is unique up to isomorphism.
\end{theorem}

A cycle is \emph{separating} if there are vertices on both sides of
it. We call a separating cycle \emph{nontrivial} if at least two
vertices lie strictly on each side. For $n\ge9$, the extremal graph in
Theorem~\ref{thm:ghosh} is an Apollonian network containing a separating
triangle. Deleting the three vertices of this triangle disconnects
the graph. Thus the maximum is smaller for 4-connected triangulations.

Czabarka, Dankelmann, Olsen and Sz\'ekely established the following
asymptotic bound for triangulations of prescribed connectivity.

\begin{theorem}[{\cite[Theorem~2]{czabarka}}]\label{thm:asymptotic}
For each $\kappa\in\{3,4,5\}$ there is a constant $C_\kappa$ such
that every $\kappa$-connected triangulation $G$ of order $n$ satisfies
\[
 W(G)\le\frac{n^3}{6\kappa}+C_\kappa n^{\frac{5}{2}}.
\]
\end{theorem}

For $\kappa=4$, Theorem~\ref{thm:asymptotic} gives the leading term
$\frac{n^3}{24}$ but leaves the coefficient of $n^2$ undetermined.
For each residue class of $n$ modulo four, Czabarka et al.%
~\cite[Eq.~(3) and Figs.~8--11]{czabarka} constructed a 4-connected
triangulation $T_n^4$ with Wiener index $\frac{n^3}{24}+\frac{n^2}{4}+O(n)$.
They conjectured that $T_n^4$ attains the maximum and that the extremal
graph is unique for all sufficiently large $n$. Their enumeration
\cite[Table~2]{czabarka} gives four nonisomorphic extremal graphs of
order nine and just one of each order from 10 to 22. The conjectured
bound also appears in~\cite[Conjecture~4.1]{ghosh}.

\Needspace{12\baselineskip}
We prove the conjecture and show that the threshold for uniqueness
is ten.

\begin{theorem}\label{thm:main}
Let $G$ be a 4-connected triangulation of order $n\ge6$. Then
\[
 W(G)\le\psi(n):=
 \begin{cases}
 \displaystyle\frac{n(n+2)(n+4)}{24}-2,& \mbox{if $n$ is even},\\[5pt]
 \displaystyle\floor{\frac{n(n+1)(n+5)}{24}}-1,& \mbox{if $n$ is odd}.
 \end{cases}
\]
For $6\le n\le9$, every such graph attains the bound. For $n\ge10$,
equality holds if and only if $G\cong X_n$, where $X_n$ is given
in Definition~\ref{def:X}.
\end{theorem}

%The key step is to show that if $n\ge10$ and $W(G)\ge\psi(n)$,
%then $G$ has a separating 4-cycle with exactly two vertices on one
%side. These vertices are adjacent and both have degree four. We
%choose the cycle so that deleting the two vertices and adding a
%diagonal yields an extremal 4-connected triangulation of order $n-2$.

The main step in the proof is to show that
every 4-connected triangulation $G$ of order $n\ge10$ with
$W(G)\ge\psi(n)$ has a separating 4-cycle with just two vertices
on one side. These vertices are adjacent and have degree four.
We choose the cycle so that deleting the two vertices and adding
a diagonal gives an extremal triangulation of order $n-2$.

\section{Preliminaries}

We write $G[S]$ for the subgraph of $G$ induced by $S\subseteq V(G)$.
For a vertex $v$, let $N_G(v)$ be its neighbourhood, $N_G[v]=N_G(v)\cup\{v\}$
and $\deg_G(v)=|N_G(v)|$. We omit the subscript $G$ when the graph
is clear from the context.

A cycle bounds two closed discs on the sphere. We identify each
disc with the subgraph drawn in it, including its boundary, and call
its interior an \emph{open side} of the cycle. A cycle is \emph{facial}
if it bounds a face. By a result of Mohar and Thomassen~\cite[Proposition~8.2.3]{mohar},
the inclusion-minimal vertex cuts of a triangulation are precisely the
vertex sets of induced nonfacial cycles. Deleting such a set leaves
exactly two components. In particular, a triangulation of order at
least five is 4-connected if and only if every triangle is facial.

In a 4-connected triangulation the ends of each edge have precisely
two common neighbours, the third vertices of the two incident faces.
The neighbours of any vertex induce a cycle in their cyclic order,
since a chord would give a nonfacial triangle. We call an edge a
\emph{$(4,4)$-edge} if both ends have degree four.

For any edge $xy$, the faces incident with $x$ or $y$ form a disc
with interior vertices $x,y$ and boundary $C(xy)$ of length
\begin{equation}\label{eq:link}
 |E(C(xy))|=\deg(x)+\deg(y)-4.
\end{equation}
Indeed, let $u,v$ be the common neighbours of $x,y$. Deleting $y$
from the cycle induced by $N(x)$ leaves a $u,v$-path of length
$\deg(x)-2$. Similarly, $N(y)\setminus\{x\}$ induces a $u,v$-path
of length $\deg(y)-2$. The paths share only $u,v$ and bound the
disc formed by the faces along them together with $xyu$ and $xyv$.
In particular, $u,v$ are opposite on $C(xy)$ if $xy$ is a
$(4,4)$-edge.

\subsection{The graphs \texorpdfstring{$X_n$}{Xn}}

\begin{figure}[htbp]
\centering
\begin{tikzpicture}[x=.92cm,y=.82cm,line cap=round,line join=round,every node/.style={font=\small}]
\foreach \xshift/\type in {0/1,6.4/2}{
 \begin{scope}[shift={(\xshift,0)}]
  \draw (0,0)--(4,0) (0,1.25)--(4,1.25);
  \foreach \i/\j in {0/0,1/1,2/2,3/3,4/0}{
   \draw (\i,0)--(\i,1.25);
   \node[below] at (\i,0) {$\j$}; \node[above] at (\i,1.25) {$\j$};
   \fill (\i,0) circle (1.7pt) (\i,1.25) circle (1.7pt);
  }
  \ifnum\type=1
    \foreach \i/\j in {0/1,1/2,3/2,4/3}{\draw[very thick] (\i,0)--(\j,1.25);}
    \node at (2,-.88) {(a)};
  \else
    \foreach \i/\j in {0/1,2/1,2/3,4/3}{\draw[very thick] (\i,0)--(\j,1.25);}
    \node at (2,-.88) {(b)};
  \fi
 \end{scope}}
\foreach \shift/\num in {1.15/1,5.2/2,9.25/3}{
  \begin{scope}[shift={(\shift,-3.05)}]
    \coordinate (l) at (-1.55,0); \coordinate (r) at (1.55,0);
    \coordinate (u) at (0,1.05); \coordinate (v) at (0,-1.05);
    \draw (l)--(u)--(r)--(v)--cycle;
    \foreach \z in {l,u,r,v}{\fill (\z) circle(1.8pt);}
    \foreach \i in {1,...,\num}{
       \coordinate (p\i) at ({.67*(\i-(\num+1)/2)},0);
       \draw (u)--(p\i)--(v);
       \fill (p\i) circle(2pt);
    }
    \draw (l)--(p1) (p\num)--(r);
    \ifnum\num>1 \draw[very thick] (p1)--(p\num);\fi
    \node[below,inner sep=3pt] at (v) {\ifcase\num\or one vertex\or two vertices\or three vertices\fi};
  \end{scope}}
\end{tikzpicture}
\caption{The two choices of diagonals between $Q_i$ (below) and $Q_{i+1}$ (above),
with the annulus cut along column $0$. The lower drawings show the three possible end discs.}\label{fig:bands}
\end{figure}
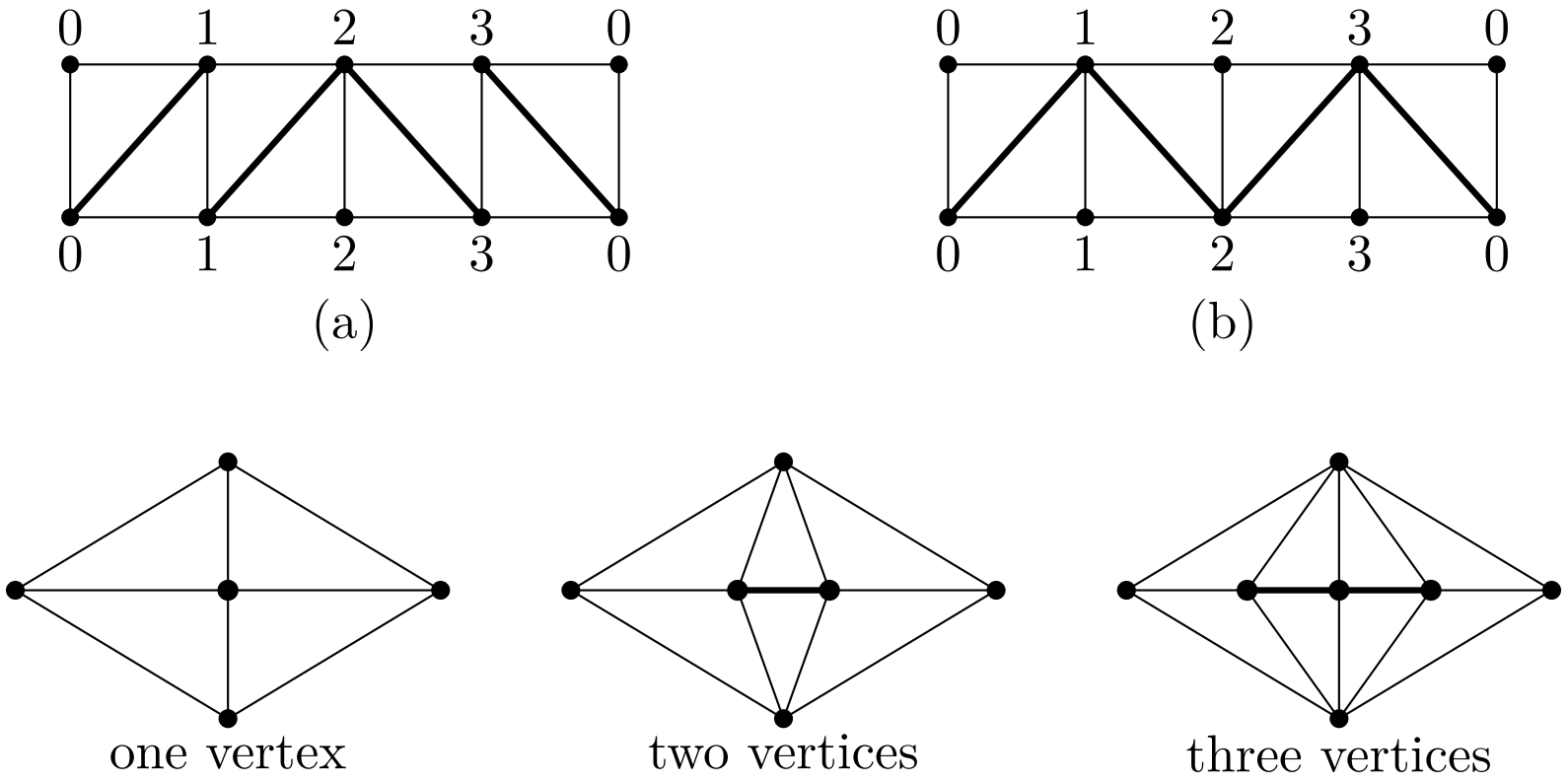

\begin{definition}\label{def:X}
Let $n\ge6$ and $k=\floor{\frac{n-2}{4}}$. Write $n=4k+s+t$,
where $(s,t)$ is specified by
\[
 \begin{array}{c|cccc}
 n-4k & 2 & 3 & 4 & 5\\ \hline
 (s,t)& (1,1)&(1,2)&(2,2)&(2,3)
 \end{array}\,.
\]
Take $k$ disjoint nested 4-cycles $Q_1,\ldots,Q_k$. Label the
vertices of each cycle $0,1,2,3$ in the same cyclic direction.
Vertices with the same label form a \emph{column}. For $1\le i<k$,
join the vertices of $Q_i$ and $Q_{i+1}$ in each column and add
one diagonal in each of the four resulting quadrilaterals.
Write $u\to v$ for the undirected edge joining the vertex labelled
$u$ on $Q_i$ to the vertex labelled $v$ on $Q_{i+1}$. In each annulus use the same pattern of
diagonals, as shown in Fig.~\ref{fig:bands}.
\[
 \begin{array}{lll}
 \text{(a)}&0\to1,\ 0\to3,\ 1\to2,\ 3\to2&\text{if }s=t=1,\\
 \text{(b)}&0\to1,\ 0\to3,\ 2\to1,\ 2\to3&\text{otherwise}.
 \end{array}
\]
In the remaining disc at $Q_1$, place a path of order $s$. Join
each vertex of the path to corners $1,3$ and its first and last
vertices to $0,2$, respectively. At $Q_k$, place a path of order
$t$ and join each vertex to $0,2$ and its first and last vertices
to $1,3$, respectively. A path of order one is joined to all four
corners. For $k=1$ the paths lie on opposite sides of $Q_1$.
Denote the resulting graph by $X_n$.
\end{definition}

\begin{lemma}\label{lem:attain}
For every $n\ge6$, $X_n$ is a 4-connected triangulation with
$W(X_n)=\psi(n)$.
\end{lemma}
\begin{proof}
Assign level $i$ to the vertices of $Q_i$ and levels $0$ and $k+1$
to the vertices of the two end paths, respectively.
All faces are triangular. Since no level contains a triangle and
adjacent vertices differ in level by at most one, every triangle
lies in an annulus or an end disc. In an annulus, the ends of a
cycle edge have just one common neighbour on the other cycle,
determined by the diagonal. In an end disc, each boundary edge
lies in one triangle with a path vertex, and each path edge lies
in two triangles with boundary vertices. All these triangles are
facial. Hence $X_n$ is 4-connected.

Consider the sixteen pairs in $V(Q_i)\times V(Q_{i+h})$,
$1\le i<i+h\le k$. A step is \emph{forward} if it increases the
level and \emph{backward} if it decreases it. A path with $p$ steps
within levels and $q$ backward steps has $h+q$ forward steps, hence
length $h+p+2q$. Only forward steps are possible on a path of length
$h$. In either pattern the four pairs in the same column and the
four specified by the diagonals have distance $h$.

In pattern (a), the only way to use two diagonals on
a forward path is to go from $0$ via $1$ or $3$ to $2$. Thus one
further pair has distance $h$ when $h\ge2$. From column $2$ on
$Q_i$ to column $0$ on $Q_{i+h}$ the distance is $h+2$. Indeed,
no forward diagonal leaves $2$ or enters $0$, so a path of length
$h+1$ would require a cycle edge joining opposite corners. Two
cycle edges suffice. All remaining distances are $h+1$. Adjacent
columns require at most one extra edge. From $1$ to $3$, or from
$3$ to $1$, one may take a diagonal to $2$ and then a cycle edge.
For $h=1$ the pair from $0$ to $2$ can be joined via $1$.

In pattern (b), each diagonal goes from an even to an odd column,
so a forward path uses at most one diagonal. The remaining eight
distances are $h+1$. For opposite even columns take a diagonal and
then a cycle edge, and for opposite odd columns reverse the order.
The sixteen distances thus sum to $16h+8$ in both patterns, except
for $h=1$ in (a), when the sum is $16h+9$.

Let $x$ lie on the first path and $y$ on $Q_j$. If $x$ has a
neighbour on $Q_1$ in the column of $y$, then $d(x,y)=j$. Otherwise
we are in (b) and the column of $y$ is even. No diagonal enters
this column, so $d(x,y)=j+1$, attained by taking one extra edge
on $Q_j$. Of the $4s$ pairs from the first path to $Q_j$, exactly
$4s-(2s+2)=2(s-1)$ require this extra step, since $2s+2$ edges
join the path to $Q_1$. Counting similarly from the other end gives
distance sums $4sj+2(s-1)$ and $4t(k+1-j)+2(t-1)$ from the two
paths to $Q_j$. The distance from $x$ to any vertex of the second
path is $k+1$, since $x$ has a neighbour in at least one even
column and each vertex of the second path has neighbours in both.

The six pairs on each $Q_i$ contribute eight. The distance sums
$w_1,w_2,w_3$ within paths of orders $1,2,3$ are $0,1,4$, respectively.
Writing $\ind{\mathcal E}$ for the indicator of a condition
$\mathcal E$, we obtain
\begin{align*}
 W(X_n)={}&8k+\sum_{h=1}^{k-1}(k-h)(16h+8)+(k-1)\ind{s=t=1}\\
 &{}+2(s+t)k(k+1)+2(s+t-2)k+st(k+1)+w_s+w_t.
\end{align*}
The sum over $h$ is $\frac{8}{3}(k^3-k)+4k(k-1)$. In the order of
Definition~\ref{def:X}, $3W(X_n)-8k^3$ takes the values
$24k^2+22k$, $30k^2+34k+9$, $36k^2+52k+18$ and $42k^2+70k+33$,
which agree with $3\psi(4k+s+t)-8k^3$.
\end{proof}

\begin{figure}[htbp]\centering
\begin{tikzpicture}[x=1.71cm,y=1.71cm,line cap=round,line join=round,font=\small]
\begin{scope}[shift={(0.0,0)}]
\coordinate (g0) at (-1.00000,0.00000);
\coordinate (g1) at (0.00000,1.73205);
\coordinate (g2) at (-0.00254,1.12395);
\coordinate (g3) at (-0.02748,0.70761);
\coordinate (g4) at (-0.13219,0.17292);
\coordinate (g5) at (1.00000,0.00000);
\coordinate (g6) at (0.34103,0.77424);
\coordinate (g7) at (0.09907,0.48842);
\coordinate (g8) at (-0.41635,0.66509);
\coordinate (g9) at (0.47211,0.30185);
\draw[black!80,line width=.46pt] (g0)--(g1) (g0)--(g3) (g0)--(g4) (g0)--(g5) (g0)--(g7) (g0)--(g8) (g1)--(g2) (g1)--(g5) (g1)--(g6) (g1)--(g8) (g2)--(g3) (g2)--(g6) (g2)--(g8) (g3)--(g6) (g3)--(g7) (g3)--(g8) (g4)--(g5) (g4)--(g7) (g4)--(g9) (g5)--(g6) (g5)--(g9) (g6)--(g7) (g6)--(g9) (g7)--(g9);
\draw[black,line width=1.45pt] (g2)--(g8) (g4)--(g9);
\foreach \i in {1,3,5,7}{\draw[fill=white,line width=.65pt] (g\i) circle(2.06pt);}
\foreach \i in {0,6}{\fill (g\i) ++(-1.76pt,-1.76pt) rectangle ++(3.52pt,3.52pt);}
\foreach \i in {2,4,8,9}{\fill (g\i) circle (2.05pt);}
\node[below] at (0,-.03) {$X_{10}$};
\end{scope}
\begin{scope}[shift={(2.31,0)}]
\coordinate (g0) at (-1.00000,0.00000);
\coordinate (g1) at (0.00000,1.73205);
\coordinate (g2) at (0.14447,1.11361);
\coordinate (g3) at (-0.39448,0.52062);
\coordinate (g4) at (-0.03693,0.15719);
\coordinate (g5) at (1.00000,0.00000);
\coordinate (g6) at (0.19477,0.74757);
\coordinate (g7) at (-0.21803,0.37916);
\coordinate (g8) at (-0.15549,1.11964);
\coordinate (g9) at (0.50133,0.24102);
\coordinate (g10) at (0.09026,0.41350);
\draw[black!80,line width=.46pt] (g0)--(g1) (g0)--(g3) (g0)--(g4) (g0)--(g5) (g0)--(g7) (g0)--(g8) (g1)--(g2) (g1)--(g5) (g1)--(g8) (g2)--(g3) (g2)--(g5) (g2)--(g6) (g2)--(g7) (g2)--(g8) (g3)--(g7) (g3)--(g8) (g4)--(g5) (g4)--(g7) (g4)--(g9) (g4)--(g10) (g5)--(g6) (g5)--(g9) (g6)--(g7) (g6)--(g9) (g6)--(g10) (g7)--(g10) (g9)--(g10);
\draw[black,line width=1.45pt] (g1)--(g8) (g3)--(g8) (g9)--(g10);
\foreach \i in {4,6}{\draw[fill=white,line width=.65pt] (g\i) circle(2.06pt);}
\foreach \i in {0,2,5,7}{\fill (g\i) ++(-1.76pt,-1.76pt) rectangle ++(3.52pt,3.52pt);}
\foreach \i in {1,3,8,9,10}{\fill (g\i) circle (2.05pt);}
\node[below] at (0,-.03) {$X_{11}$};
\end{scope}
\begin{scope}[shift={(4.62,0)}]
\coordinate (g0) at (-1.00000,0.00000);
\coordinate (g1) at (0.00000,1.73205);
\coordinate (g2) at (0.31362,0.86937);
\coordinate (g3) at (-0.02830,0.85855);
\coordinate (g4) at (-0.31382,0.16096);
\coordinate (g5) at (1.00000,0.00000);
\coordinate (g6) at (0.32578,0.56059);
\coordinate (g7) at (-0.05850,0.58267);
\coordinate (g8) at (-0.37827,0.77776);
\coordinate (g9) at (-0.00490,1.20546);
\coordinate (g10) at (0.47767,0.21846);
\coordinate (g11) at (0.03533,0.36479);
\draw[black!80,line width=.46pt] (g0)--(g1) (g0)--(g3) (g0)--(g4) (g0)--(g5) (g0)--(g7) (g0)--(g8) (g1)--(g2) (g1)--(g5) (g1)--(g8) (g1)--(g9) (g2)--(g3) (g2)--(g5) (g2)--(g6) (g2)--(g7) (g2)--(g9) (g3)--(g7) (g3)--(g8) (g3)--(g9) (g4)--(g5) (g4)--(g7) (g4)--(g10) (g4)--(g11) (g5)--(g6) (g5)--(g10) (g6)--(g7) (g6)--(g10) (g6)--(g11) (g7)--(g11) (g8)--(g9) (g10)--(g11);
\draw[black,line width=1.45pt] (g8)--(g9) (g10)--(g11);
\foreach \i in {1,3,4,6}{\draw[fill=white,line width=.65pt] (g\i) circle(2.06pt);}
\foreach \i in {0,2,5,7}{\fill (g\i) ++(-1.76pt,-1.76pt) rectangle ++(3.52pt,3.52pt);}
\foreach \i in {8,9,10,11}{\fill (g\i) circle (2.05pt);}
\node[below] at (0,-.03) {$X_{12}$};
\end{scope}
\begin{scope}[shift={(6.93,0)}]
\coordinate (g0) at (-1.00000,0.00000);
\coordinate (g1) at (0.00000,1.73205);
\coordinate (g2) at (0.27390,0.96221);
\coordinate (g3) at (-0.06233,0.89191);
\coordinate (g4) at (-0.17107,0.13806);
\coordinate (g5) at (1.00000,0.00000);
\coordinate (g6) at (0.26310,0.69908);
\coordinate (g7) at (-0.35064,0.40740);
\coordinate (g8) at (-0.36485,0.82595);
\coordinate (g9) at (-0.01170,1.23204);
\coordinate (g10) at (0.58510,0.19460);
\coordinate (g11) at (0.25154,0.37490);
\coordinate (g12) at (-0.10883,0.36022);
\draw[black!80,line width=.46pt] (g0)--(g1) (g0)--(g3) (g0)--(g4) (g0)--(g5) (g0)--(g7) (g0)--(g8) (g1)--(g2) (g1)--(g5) (g1)--(g8) (g1)--(g9) (g2)--(g3) (g2)--(g5) (g2)--(g6) (g2)--(g7) (g2)--(g9) (g3)--(g7) (g3)--(g8) (g3)--(g9) (g4)--(g5) (g4)--(g7) (g4)--(g10) (g4)--(g11) (g4)--(g12) (g5)--(g6) (g5)--(g10) (g6)--(g7) (g6)--(g10) (g6)--(g11) (g6)--(g12) (g7)--(g12) (g8)--(g9) (g10)--(g11) (g11)--(g12);
\draw[black,line width=1.45pt] (g8)--(g9) (g10)--(g11) (g11)--(g12);
\foreach \i in {1,3}{\draw[fill=white,line width=.65pt] (g\i) circle(2.06pt);}
\foreach \i in {0,2,4,5,6,7}{\fill (g\i) ++(-1.76pt,-1.76pt) rectangle ++(3.52pt,3.52pt);}
\foreach \i in {8,9,10,11,12}{\fill (g\i) circle (2.05pt);}
\node[below] at (0,-.03) {$X_{13}$};
\end{scope}
\end{tikzpicture}
\caption{The graphs $X_{10},\ldots,X_{13}$. Solid circles, open circles and squares
represent vertices of degree four, five and six, respectively. The thick edges are the $(4,4)$-edges.}\label{fig:ends}
\end{figure}
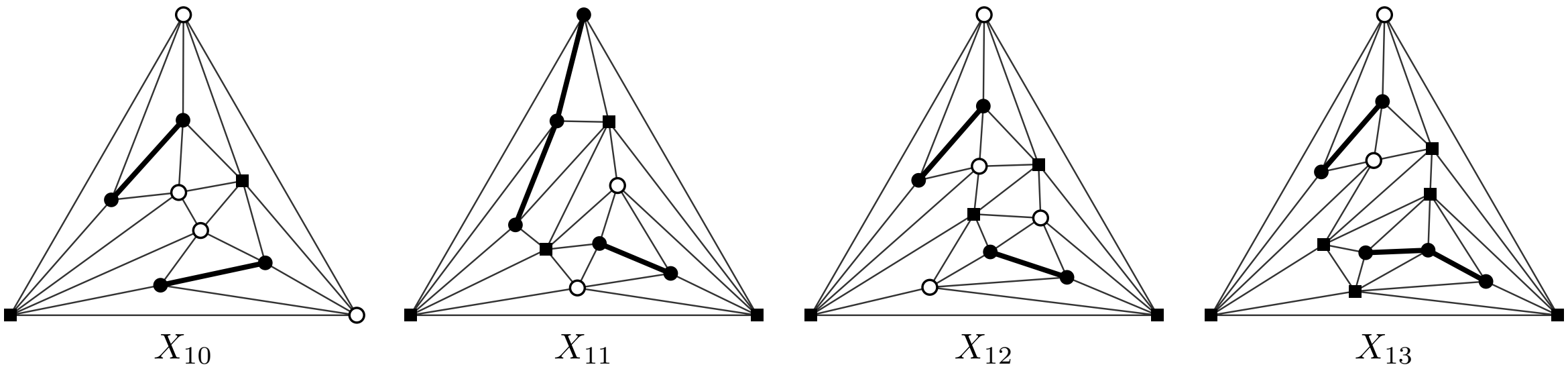

For a $(4,4)$-edge $e=xy$, let $A_e=\{x,y\}\cup(N(x)\cap N(y))$.
Figure~\ref{fig:ends} shows the four graphs $X_n$ with $k=2$.

\begin{lemma}\label{lem:ends}
For $m\ge10$, the $(4,4)$-edges of $X_m$ whose common neighbours
have degree five form a single orbit under automorphisms.
If $m$ is even, there are exactly two such edges $e,f$. The sets
$A_e,A_f$ partition the vertices of degree four or five. No end of
$e$ has a neighbour in $A_f$, and no end of $f$ has a neighbour in $A_e$.
\end{lemma}
\begin{proof}
Write $m=4k+s+t$ as in Definition~\ref{def:X}. Then $k\ge2$.
Every vertex on an end path has degree four. Each vertex on an
intermediate cycle has two neighbours on that cycle, two in its
column and two along diagonals. Counting the neighbours on the end
paths and in the adjacent annuli gives the following degrees on
$Q_1$ and $Q_k$, in column order.
\[
 \begin{array}{c|cc}
 (s,t)&Q_1&Q_k\\ \hline
 (1,1)&(6,5,4,5)&(4,5,6,5)\\
 (1,2)&(6,4,6,4)&(5,6,5,6)\\
 (2,2)&(6,5,6,5)&(5,6,5,6)\\
 (2,3)&(6,5,6,5)&(6,6,6,6)
 \end{array}
\]
In pattern (a), the vertex of the first path and corner $2$ of $Q_1$
form a $(4,4)$-edge $e$ with common neighbours $1,3$ on $Q_1$. Reversing the
order of the cycles and interchanging columns $0,2$ gives an
automorphism taking $e$ to the corresponding edge $f$ at corner $0$
of $Q_k$. Even for $k=2$, neither end of $e$ has a neighbour in
$A_f$, since the only neighbour on $Q_2$ of either end of $e$ is corner $2$.

In pattern (b), each end path of order two gives a $(4,4)$-edge
whose common neighbours have degree five. The remaining $(4,4)$-edges,
if any, form a path of order three. For $s=1$ this path consists
of the first path vertex and corners $1,3$ of $Q_1$, and for $t=3$
it is the second end path. In either case its two edges have the
same common neighbours, namely corners $0,2$ of degree six on the
corresponding end cycle. For $s=t=2$, reversing the order of the
cycles and sending column $i$ to $i+1$ modulo four preserves the
diagonals and interchanges the end paths. Each path vertex is
mapped to the vertex with the corresponding neighbours.

For even $m$ the degree table shows that $A_e,A_f$ partition the
vertices of degree four or five. In pattern (b) each end of $e$
or $f$ has all its neighbours on its own path and end cycle.
\end{proof}

\subsection{Distance levels}

For a nonempty set $S$ of vertices of a connected graph $G$, define
the distance from $x$ to $S$ and the \emph{status} of $S$ by
\[
 d_G(x,S)=\min_{z\in S}d_G(x,z),\qquad
 \sigma_G(S)=\sum_{x\in V(G)}d_G(x,S).
\]
We abbreviate $\{v\}$ to $v$ and $V(C)$ to $C$ in this notation.
In particular, $\sum_{v\in V(G)}\sigma_G(v)=2W(G)$. The $i$th
\emph{level} from $S$ is $L_i(S)=\{x\in V(G):d_G(x,S)=i\}$.
The last nonempty level is \emph{terminal}. Since adjacent vertices
differ in level by at most one, every nonterminal positive level
separates $S$ from all later levels.

For integers $q\ge1$ and $m\ge0$, let $r$ be the least nonnegative
residue of $m$ modulo $q$ and put
\begin{equation}\label{eq:S}
 S_q(m)=\sum_{j=1}^m\ceil{\frac{j}{q}}
       =\frac{m^2+qm+r(q-r)}{2q}.
\end{equation}
The formula follows by grouping the summands in blocks of $q$.
We have $S_q(m+q)=S_q(m)+m+q$.

Suppose that $m=|V(G)\setminus S|$ and every nonterminal positive
level has at least $q$ vertices. Then $\sigma_G(S)\le S_q(m)$
(cf.~\cite[Lemmas~2.3--2.5]{ghosh}).
Indeed, if the $j$th smallest positive distance is $i$, the first
$i-1$ positive levels account for at least $q(i-1)$ of the preceding
$j-1$ entries. Thus $i\le\ceil{\frac{j}{q}}$. Equality in the sum
holds precisely when each entry attains its bound. For $m>0$, this
means that every nonterminal positive level has size $q$ and the
last level has size at most $q$. In a 4-connected graph we may take
$q=4$, whether or not $G[S]$ is connected.

\begin{lemma}\label{lem:layer}
	Let $G$ be a 4-connected triangulation and let $S$ induce a nonempty
	connected subgraph of $G$. If a nonterminal level $L_i(S)$, $i\ge1$,
	has at most five vertices, it contains an induced cycle separating
	all earlier levels from all later levels.
\end{lemma}

\begin{proof}
	Write $L=L_i(S)$ and let $X$ and $Y$ be the unions of the earlier
	and later levels, respectively. For each $j\ge1$, every vertex of
	$L_j(S)$ has a neighbour in $L_{j-1}(S)$, as can be seen by
	considering a shortest path from this vertex to $S$. Thus every
	vertex of $X\setminus S$ can be joined to $S$ by a path entirely
	contained in $G[X]$. Since $G[S]$ is connected, so is $G[X]$.
	Moreover, every vertex of $L$ has a neighbour in
	$L_{i-1}(S)\subseteq X$.
	
	Each component of $G[Y]$ has at least four neighbours in $L$,
	since these neighbours separate it from $X$ and $G$ is
	4-connected. If $G[Y]$ had two distinct components, they would
	have at least $8-|L|\ge3$ common neighbours in $L$. Contracting
	these two components and $G[X]$ to three distinct vertices would
	yield a $K_{3,3}$ minor, contrary to the planarity of $G$.
	Hence $G[Y]$ is connected.
	
	Let $T$ be the set of vertices in $L$ with a neighbour in $Y$.
	Then $G-T$ has exactly two components, induced by $Y$ and by
	$X\cup(L\setminus T)$, respectively. Each vertex of $T$ has a neighbour in both components of
	$G-T$. Consequently, for every $z\in T$, the graph
	$G-(T\setminus\{z\})$ is connected. It follows that no
	proper subset of $T$ is a vertex cut. Hence $T$ is an
	inclusion-minimal vertex cut. By Mohar and Thomassen~\cite[Proposition~8.2.3]{mohar},
	$G[T]$ is a nonfacial cycle. The two components lie on opposite
	sides of this cycle, since an empty side of an induced cycle in
	a triangulation would be a face.
\end{proof}

For $m\ge0$ put
\[
 U(m)=S_5(m)+\ind{m>0,\,5\mid m},\qquad
 V(m)=S_6(m)+\ind{m\ge5,\,m\bmod6\in\{0,5\}}.
\]
By~\eqref{eq:S}, $U(0)=0$ and $U(m)=\floor{\frac{m^2+5m+10}{10}}$
for $m>0$. In particular, $U(m)$ is strictly increasing.

\begin{lemma}\label{lem:packing}
Let $G$ be a 4-connected triangulation of order $n$ with no nontrivial
separating 4-cycle. Suppose that $G[S]$ is connected and $|S|\ge2$.
Put $m=n-|S|$ and let $v$ be a vertex of degree $d$. Then
\[
 \sigma_G(S)\le U(m),\qquad \sigma_G(v)\le n-1+U(n-1-d).
\]
If $G$ also has no nontrivial separating 5-cycle, then
\[
 \sigma_G(S)\le V(m),\qquad \sigma_G(v)\le n-1+V(n-1-d).
\]
\end{lemma}
\begin{proof}
Take $q=5$ in the first case and $q=6$ in the second. A positive
level with at least two vertices beyond it has size at least $q$.
Otherwise Lemma~\ref{lem:layer} gives a separating cycle of length
less than $q$ with at least two vertices on each side, since $|S|\ge2$.

If every nonterminal positive level has size at least $q$, then
$\sigma_G(S)\le S_q(m)$. Otherwise the penultimate level has fewer than
$q$ vertices and the last level consists of a single vertex. Decreasing its
distance by one merges the last two levels and gives a sum at most
$S_q(m)$. The original sum can exceed $S_q(m)$ only by one, in
which case equality holds after merging. Then all earlier positive
levels have size $q$ and the merged level has size between five and
$q$, since the penultimate level had at least four vertices.
For $q=5$ this requires $m>0$ and $5\mid m$. For $q=6$ it requires
$m\ge5$ and $m\equiv0,5\pmod6$. These are the corrections in $U$
and $V$, respectively.

Finally, $d_G(x,v)=1+d_G(x,N_G[v])$ for $x\ne v$. Applying the
bounds just proved to the connected set $N_G[v]$ gives the vertex
bounds, since $\sigma_G(v)=n-1+\sigma_G(N_G[v])$.
\end{proof}

\subsection{Separating cycles}

Let $G$ be a 4-connected triangulation of order $n$ with a
nontrivial separating 4- or 5-cycle. Choose such a cycle $C$ of
minimum length $\ell$ and, subject to this, minimize the number
of vertices on its smaller open side. Write $C=c_0c_1\cdots c_{\ell-1}c_0$,
with subscripts taken modulo $\ell$. Let $A,B$ be the vertex sets
on its two open sides, where
\begin{equation}\label{eq:order}
 2\le a=|A|\le b=|B|,\qquad n=a+b+\ell.
\end{equation}
We call the vertices $c_i$ the \emph{corners} of $C$. A chord of a
separating 4-cycle would give a separating triangle. A chord of a
5-cycle cuts off a facial triangle, leaving a 4-cycle that is still
nontrivial if the 5-cycle was nontrivial. Hence $C$ is induced, and
$G[A],G[B]$ are the two components of $G-V(C)$
by~\cite[Proposition~8.2.3]{mohar}.

Let $D_A,D_B$ be the closed discs bounded by $C$ containing $A,B$,
respectively. In either disc the face incident with each boundary
edge has an interior third vertex, since $C$ has no chord. Form
$H_A$ from $D_A$ by adding a vertex $w_A$ on the other side of $C$
and joining it to all corners. One can define $H_B$ and $w_B$ similarly. Both
graphs are 4-connected triangulations, since all old and new
triangles are facial.

The disc $D_A$ is isometric in $G$ and in $H_A$, that is, distances
between its vertices are the same in all three graphs. Indeed, any
part of a path leaving the disc and returning to it has length at
least two and may be replaced by a path on $C$ of length at most
two. The same holds for $D_B$.

\begin{lemma}\label{lem:shore}
With the notation of~\eqref{eq:order}, either $a=2$ or $a\ge\ell$.
In the latter case, $H_A$ has no nontrivial separating 4-cycle
and the third vertices $v_i$ of the faces incident with $c_ic_{i+1}$
in $D_A$ are distinct and satisfy
$N(v_i)\cap V(C)=\{c_i,c_{i+1}\}$.
\end{lemma}
\begin{proof}
Suppose that $a=3$. Since $G[A]$ is connected, $e=|E(G[A])|$ is
two or three. By Euler's formula, $D_A$ has $3a+2\ell-3$ edges,
of which $3a+\ell-3-e$ join $A$ to $C$. Hence
$\sum_{x\in A}\deg(x)=6+\ell+e$. If $e=2$, the ends of either edge
of $G[A]$ have degree sum at most $\ell+4$, since the remaining
vertex has degree at least four. If $e=3$, the two smallest degrees
sum to at most $\floor{\frac{2(9+\ell)}{3}}=\ell+4$. In either case
\eqref{eq:link} gives a cycle of length at most $\ell$ with two
vertices on one open side and at least $n-\ell-2\ge4$ on the other.
This contradicts the choice of $C$.

Let $a\ge4$. If $z\in A$ has two nonconsecutive neighbours on $C$,
the two edges from $z$ to these neighbours divide $D_A$ into discs
with boundary lengths $4$ and $\ell$. Their interiors contain
$a-1\ge3$ vertices in all. One disc therefore has between two and
$a-1$ interior vertices, with all of $B$ on the other side of its
boundary. This again contradicts the choice of $C$. Hence each vertex
of $A$ has at most two neighbours on $C$, and these are consecutive
when there are two. The assertions about the $v_i$ follow, giving
$a\ge\ell$.

Finally, a nontrivial separating 4-cycle $C'$ in $H_A$ cannot
contain $w_A$. Otherwise the opposite vertex belongs to $A$ and
is adjacent to two nonconsecutive corners, since $C'$ is induced.
Thus $C'$ lies in $D_A$ and uses a vertex of $A$, as $C$ itself
has only $w_A$ on one open side in $H_A$. All corners off $C'$ lie
on the side of $w_A$, being adjacent to it. Replacing $w_A$ and
its incident edges by $D_B$ gives a 4-cycle in $G$ with between
two and $a-1$ vertices on one open side and all of $B$ on the other,
a contradiction.
\end{proof}

\Needspace{7\baselineskip}
Assume $a\ge4$ for the rest of this subsection. Write $d=d_G$.
For $y\in B$ let $M(y)$ be the set of corners closest to $y$. Put
\[
 s_A=\sum_{x\in A}d(x,C),\quad s_B=\sum_{y\in B}d(y,C),\quad
 r_i=\sum_{x\in A}d(x,c_i),\quad
 K_y=\sum_{x\in A}\bigl(d(x,y)-d(y,C)\bigr).
\]
The pairs in $A\times B$ contribute $a s_B+\sum_{y\in B}K_y$ to
$W(G)$. All other pairs are counted once in $W(D_A)+W(D_B)$,
except that pairs of corners are counted twice. Their contribution
is $W(C)$, since $C$ is induced and has diameter two. By isometry,
$W(D_A)=W(H_A)-\sigma_{H_A}(w_A)=W(H_A)-s_A-a-\ell$, and similarly
for $D_B$. Hence
\begin{equation}\label{eq:cut}
 W(G)=W(H_A)+W(H_B)+(a-1)s_B+\sum_{y\in B}K_y-s_A-a-b-2\ell-W(C).
\end{equation}

If $c_i\in M(y)$, then $d(x,y)\le d(x,c_i)+d(y,C)$ for every
$x\in A$, whence $K_y\le r_i$. We can improve this bound when a
neighbour of $c_i$ on $C$ also belongs to $M(y)$.

\begin{lemma}\label{lem:closest}
For each $i$ and each $y\in B$ with $c_i\in M(y)$,
\begin{equation}\label{eq:closest}
 K_y\le r_i-|M(y)\cap\{c_{i-1},c_{i+1}\}|,\qquad
 r_i\le R_\ell(a):=
 \begin{cases}
 a-1+U(a-1),&\ell=4,\\
 a-2+U(a),&\ell=5.
 \end{cases}
\end{equation}
\end{lemma}
\begin{proof}
If $c_{i+1}\in M(y)$, a path from $v_{i+1}$ to $y$ through
$c_{i+1}$ saves one edge over the route through $c_i$, since
$d(v_{i+1},c_{i+1})=1$ and $d(v_{i+1},c_i)=2$. Similarly, if
$c_{i-1}\in M(y)$, we save one edge for $v_{i-2}$ by using
$c_{i-1}$. By Lemma~\ref{lem:shore}, $v_{i+1}$ and $v_{i-2}$ are distinct,
so both savings can be counted.

In $H_A$, the corner $c_i$ is adjacent to
$w_A,c_{i-1},c_{i+1},v_{i-1}$ and $v_i$, so $d_i=\deg_{H_A}(c_i)\ge5$.
Since $H_A$ has order $a+\ell+1$, by Lemmas~\ref{lem:packing}
and~\ref{lem:shore} we have
\begin{equation}\label{eq:ri}
 r_i=\sigma_{H_A}(c_i)-1-\sigma_C(c_i)
 \le a+\ell-1-\sigma_C(c_i)+U(a+\ell-d_i).
\end{equation}
Now $\sigma_C(c_i)$ is four for $\ell=4$ and six for $\ell=5$.
The bound on $r_i$ follows since $U(x)$ is increasing.
\end{proof}

The distances from the vertices of $B$ to $V(D_A)$ are precisely
their distances to $C$. Thus $s_B\le S_4(b)$. If $\ell=5$, the
choice of $\ell$ excludes nontrivial separating 4-cycles in $G$,
so Lemma~\ref{lem:packing} gives $s_B\le U(b)$. Put $B_4(b)=S_4(b)$
and $B_5(b)=U(b)$. Replacing $s_B$ by $B_\ell(b)$ and every $K_y$
by $R_\ell(a)$ in~\eqref{eq:cut} increases the right-hand side by
\begin{equation}\label{eq:J}
 J_\ell=(a-1)\bigl(B_\ell(b)-s_B\bigr)+\sum_{y\in B}\bigl(R_\ell(a)-K_y\bigr).
\end{equation}
Each summand is nonnegative by Lemma~\ref{lem:closest} and the
bound on $s_B$. To state our lower bound on $J_\ell$, let $\nu_b$
have period four with $(\nu_0,\nu_1,\nu_2,\nu_3)=(0,1,2,1)$.
Set $\eta_4=\eta_5=0$ and
$\eta_a=U(a-1)-U(a-2)$ for $a\ge6$.

\begin{lemma}\label{lem:four}
If $\ell=5$, then $J_5\ge5$. If $\ell=4$, then
\begin{equation}\label{eq:T}
 J_4\ge T(a,b):=
 \begin{cases}
 \displaystyle 3\floor{\frac{b-1}{4}}+2,&a=4,\\[4pt]
 b+\nu_b+\eta_a,&a\ge5.
 \end{cases}
\end{equation}
\end{lemma}
\begin{proof}
Suppose first that $\ell=5$. No vertex $y\in B$ is adjacent to four
corners. Otherwise, after relabelling, $y$ is adjacent to $c_0,c_1,c_2,c_3$.
The three triangles $yc_ic_{i+1}$, $0\le i\le2$, are facial. The
remaining $b-1\ge4$ vertices of $B$ lie inside $yc_3c_4c_0y$, a
nontrivial separating 4-cycle.

For each edge of $C$, consider the third vertex $y$ of its incident
face in $D_B$. Both ends of the edge belong to $M(y)$. If $y$
occurs once, then $R_5(a)-K_y\ge1$ by~\eqref{eq:closest}. If it
occurs twice, the two edges are consecutive, since $y$ has at most
three neighbours on $C$. Applying~\eqref{eq:closest} at their common
end gives $R_5(a)-K_y\ge2$. Thus each distinct $y$ contributes at
least its number of occurrences, giving $J_5\ge5$.

Now let $\ell=4$, $R=R_4(a)$ and $C_0=C$. Let $h\ge0$ be maximal
such that the first $h$ positive levels from $V(D_A)$ are nonterminal
and each has size four. By Lemma~\ref{lem:layer} these levels
induce nested 4-cycles $C_1,\ldots,C_h$. Since each separates earlier
from later levels, no vertex lies in the open annulus between two
successive cycles.

If $h\ge1$, fix a vertex of $A$ and a vertex beyond $C_h$. By
Menger's theorem four internally disjoint paths join them. Each path
meets each $C_j$, $0\le j\le h$, exactly once, since the paths
together use all four vertices of $C_j$. Between successive cycles
these paths give a perfect matching that preserves cyclic order.
Carry the labels of $C$ along the matchings. The four matching
edges in each annulus divide it into four quadrilaterals, each
with one diagonal.

Fix $1\le j\le h$. Let $u_i,y_i$ be the vertices in column $i$ on
$C_1,C_j$, respectively, and let $e_i$ count the diagonals of the
first annulus incident with $u_i$. The column gives a path of length
$j$ from $c_i$ to $y_i$. Replacing its first edge by a diagonal
$c_tu_i$ gives a path of the same length from $c_t$, where $t=i\pm1$.
Thus $c_i,c_t\in M(y_i)$ and~\eqref{eq:closest} gives
$K_{y_i}\le r_i-e_i$. Since $\sum_{i=0}^3 e_i=4$, on every such
level we have
\begin{equation}\label{eq:ring}
 \sum_{y\in V(C_j)}(R-K_y)\ge4+\sum_{i=0}^3(R-r_i).
\end{equation}

Let $m=b-4h=4q+t$, where $1\le t\le4$. For each edge of $C_h$,
take the third vertex of its incident face on the side containing
the remaining $m$ vertices. This vertex lies beyond level $h$ and
can be reached from $C$ by following either column for $h$ steps
and then taking one more edge. Thus both corresponding corners
of $C$ are closest to it, also when $h=0$.

If $m\ge2$, none of these vertices is adjacent to all of $C_h$,
since the four facial triangles would fill the disc. As for $\ell=5$,
each third vertex occurs on at most two edges, consecutive if there
are two. Their total contribution to~\eqref{eq:J} is at least four.
If $m=1$, all four corners are closest to the only remaining vertex,
so it contributes at least two.

Let $s'$ be the sum of the distances of the remaining $m$ vertices
to $C_h$. For each such vertex its distance to $C$ is $h$ plus
its distance to $C_h$, since every path to $C$ meets $C_h$. Thus
\[
 s_B=4\sum_{j=1}^h j+hm+s',\qquad
 S_4(b)-s_B=S_4(m)-s'
\]
by~\eqref{eq:S}. If $m\ge5$, the next level has at least five
vertices by maximality of $h$, even if it is terminal. Subtracting
one from each of the $m$ distances leaves at most $m-5$ positive
entries. Each nonterminal positive level still has size at least
four, so $s'\le m+S_4(m-5)$. Consequently,
\[
 S_4(b)-s_B\ge S_4(m-4)-S_4(m-5)=q.
\]
For $m\le4$ this bound holds since $q=0$. Combining these estimates
with~\eqref{eq:ring} gives
\begin{equation}\label{eq:raw}
 J_4\ge 4h+h\sum_{i=0}^3(R-r_i)+(a-1)q+
 \begin{cases}2,&m=1,\\4,&m\ge2.\end{cases}
\end{equation}
For $a=4$ the right-hand side is at least
$3(h+q)+2=3\floor{\frac{b-1}{4}}+2$. For $a\ge5$ it is at least
$b+\nu_b$, since $b=4(h+q)+t$, $t+\nu_t\le4$ and $1+\nu_1=2$.

It remains to account for $\eta_a$ when $a\ge6$. Some corner has
degree at least six in $H_A$. Otherwise each has exactly two
neighbours in $A$, so the first level from $V(D_B)$ consists of
$v_0,v_1,v_2,v_3$. By Lemma~\ref{lem:layer} it induces a 4-cycle
with $a-4\ge2$ vertices beyond it, contrary to the minimality of $a$.
For a corner $c_i$ of degree at least six, \eqref{eq:ri} gives
$R-r_i\ge U(a-1)-U(a-2)=\eta_a$. If $h\ge1$, this term is already
included in~\eqref{eq:raw}. If $h=0$, let $y$ be the third vertex
in $B$ on $c_ic_{i+1}$. We counted at most two units for $y$, whereas
$R-K_y\ge\eta_a+1$ by~\eqref{eq:closest}. As $q\ge1$ and $a\ge6$, we have
\[
 J_4\ge(a-1)q+4+\eta_a-1\ge4q+4+\eta_a\ge b+\nu_b+\eta_a.
 \qedhere
\]
\end{proof}

\Needspace{10\baselineskip}
\section{Proof of Theorem \texorpdfstring{\ref{thm:main}}{\getrefnumber{thm:main}}}
By  Lemma~\ref{lem:attain}, the bound in Theorem~\ref{thm:main}
is attained by $X_n$. It remains  to prove that $W(G)\leq \psi(n)$
and to characterize the graphs for which equality holds.
We proceed by induction
on $n$. If $d_G(x,y)\ge3$, then $L_1(x)$ and $L_2(x)$ are nonterminal,
so $n\ge1+4+4+1=10$. For $6\le n\le9$ every nonadjacent pair is
therefore at distance two. Since $G$ has $3n-6$ edges,
\[
 W(G)=2\binom{n}{2}-(3n-6)=n^2-4n+6=\psi(n).
\]
Uniqueness fails at order nine. The bipyramid over a 7-cycle 
%(the graph obtained by adding two nonadjacent vertices on opposite sides of a 7-cycle and joining each to all seven vertices of the cycle)
 is 4-connected, since all its triangles are facial. Its maximum degree
is seven, whereas that of $X_9$ is six.

Let $n\ge10$ and assume the theorem for smaller orders. Suppose
that $G$ is a 4-connected triangulation of order $n$ with
\begin{equation}\label{eq:ext}
 W(G)\ge\psi(n).
\end{equation}
We shall show that $G\cong X_n$. For integers $x\ge6$ we use
\begin{equation}\label{eq:psi}
 P(x):=\frac{x(x+2)(x+4)}{24}-2,\qquad
 P(x)-\psi(x)=
 \begin{cases}
 0,&x\equiv0\pmod2,\\[2pt]
 \frac{x-4}{8},&x\equiv1\pmod4,\\[3pt]
 \frac{x-8}{8},&x\equiv3\pmod4.
 \end{cases}
\end{equation}
Indeed, for odd $x$ the product $x(x+1)(x+5)$ is divisible by
three and is congruent to four or zero modulo eight according as
$x\equiv1$ or $3\pmod4$.

\begin{claim}\label{cl:cycle}
$G$ has a nontrivial separating 4- or 5-cycle.
\end{claim}
\begin{proof}
Suppose otherwise. For each vertex $v$ of degree $d$,
by Lemma~\ref{lem:packing} we have
\begin{equation}\label{eq:sigma}
 \sigma(v)\le n-1+V(n-1-d)\le n-\frac{1}{3}+\frac{(n+2-d)^2}{12}.
\end{equation}
For the second inequality, note that $12V(m)\le m^2+6m+17$.
In~\eqref{eq:S} we have $r(6-r)\le9$, and the extra unit in $V(m)$
occurs only for $r=0,5$, when $r(6-r)\le5$.

Suppose first that $G$ has minimum degree four. Each neighbour of
a vertex of degree four has degree at least six, since otherwise
\eqref{eq:link} gives a cycle of length at most five with two vertices
on one open side and at least $n-7\ge3$ on the other.
Let $p,r,t$ count the vertices of degree four, five and at least
six, respectively. The $4p$ edges incident with vertices of degree
four form a bipartite planar graph on $p+t$ vertices. Hence
$4p\le2(p+t)-4$, so $t\ge p+2$. By Euler's formula, we have
\[
 0\le\sum_{\deg(v)\ge6}(\deg(v)-6)=2p+r-12=n+p-t-12\le n-14.
\]
Thus $n\ge14$ and every degree is at most $6+(n-14)=n-8$. Since
$(n-2)^2-(n+2-d)^2=(d-4)(2n-d)\ge(d-4)(n+8)$ and
$\sum_v(\deg(v)-4)=2n-12$, summing~\eqref{eq:sigma} yields
\[
 2W(G)\le n\left(n-\frac{1}{3}+\frac{(n-2)^2}{12}\right)
 -\frac{(n+8)(2n-12)}{12}
 =\frac{n^3}{12}+\frac{n^2}{2}-\frac{n}{3}+8.
\]
By~\eqref{eq:psi}, $2\psi(n)$ exceeds this by $n-12$ for even $n$
and by at least $\frac{3n}{4}-11$ for odd $n\ge15$.

Now let the minimum degree be at least five. Since
$\sum_v(\deg(v)-5)=n-12$, we have $n\ge12$ and $d\le n-7$.
For $n=12$, $V(n-1-d)\le7$ and~\eqref{eq:sigma} gives
$W(G)\le108<\psi(12)=110$. For $n=13$, $V(n-1-d)\le8$ and
$W(G)\le130<\psi(13)=135$.

For $n\ge14$,
$(n-3)^2-(n+2-d)^2=(d-5)(2n-1-d)\ge(d-5)(n+6)$.
Summing~\eqref{eq:sigma} now gives
\[
 2W(G)\le\frac{n^3}{12}+\frac{n^2}{2}+\frac{5n}{12}
          -\frac{(n-12)(n+6)}{12}<2\psi(n),
\]
since $\frac{(n-12)(n+6)}{12}\ge\frac{40}{12}>3$ and
$2\psi(n)\ge\frac{n^3}{12}+\frac{n^2}{2}+\frac{5n}{12}-3$
by~\eqref{eq:psi}. Both cases contradict~\eqref{eq:ext}.
\end{proof}

\Needspace{10\baselineskip}
By Claim~\ref{cl:cycle}, choose $C,A,B$ as in~\eqref{eq:order}. Since
$a,b\ge2$, both $H_A$ and $H_B$ have order less than $n$.

\begin{claim}\label{cl:side}
	$a=2$.
\end{claim}
\begin{proof}
	Suppose otherwise. By Lemma~\ref{lem:shore}, $a\ge\ell$.
	If $a\ge5$, then $H_A$ has order $m=a+\ell+1\ge10$ and no
	nontrivial separating 4-cycle, whereas $X_m$ has one by
	Lemma~\ref{lem:ends} and~\eqref{eq:link}. Thus $H_A\not\cong X_m$,
	so induction and integrality give $W(H_A)\le\psi(m)-1$.
	
	Using the inductive bounds, $s_A\ge a$ and~\eqref{eq:J}
	in~\eqref{eq:cut}, we obtain
	\begin{equation}\label{eq:gap}
		\psi(n)-W(G)\ge L_\ell(a,b)+J_\ell+\ind{a\ge5},
	\end{equation}
	where
	\begin{align*}
		L_\ell(a,b)=\psi(n)-\psi(a+\ell+1)-\psi(b+\ell+1)
		-(a-1)B_\ell(b)-bR_\ell(a)+2a+b+2\ell+W(C).
	\end{align*}
	For $x\ge8$, \eqref{eq:psi} gives
	$P(x)-\frac{x-4}{8}\le\psi(x)\le P(x)$.
	We apply the lower bound to $\psi(n)$ and the upper bound to
	$\psi(a+\ell+1)$ and $\psi(b+\ell+1)$. To bound $B_\ell(b)$ and
	$R_\ell(a)$ from above, we use~\eqref{eq:S} and
	$10U(x)\le x^2+5x+10$.
	
	\smallskip\noindent\emph{Case 1. $\ell=5$.}
	Here $a\ge5$ and $W(C)=15$. Since $J_5\ge5$ by
	Lemma~\ref{lem:four}, it suffices to prove $L_5(a,b)>-6$.
	Substituting $10B_5(b)=10U(b)\le b^2+5b+10$ and
	$10R_5(a)=10(a-2)+10U(a)\le a^2+15a-10$
	in the definition of $L_5(a,b)$ gives
	\begin{align*}
		40L_5(a,b)
		&\ge 40\bigl(P(a+b+5)-P(a+6)-P(b+6)\bigr)-5(a+b+1)\\
		&\quad-4(a-1)(b^2+5b+10)-4b(a^2+15a-10)+40(2a+b+25)\\
		&=(a-1)b^2+(a^2-10a+20)b-5a^2-40a+40.
	\end{align*}
	Subtracting the value at $b=a$ from the last expression gives
	$(b-a)\bigl((a-1)(b-a)+3(a-2)^2+8\bigr)\ge0$. Hence
	$20L_5(a,b)\ge(a+2)(a^2-10a+10)$. This product is $-105$
	for $a=5$ and $t^3+10t^2+2t-112$ for $a=6+t$, $t\ge0$.
	Thus $L_5(a,b)\ge-\frac{112}{20}>-6$.
	
	\smallskip\noindent\emph{Case 2. $\ell=4$.}
	Put $\Lambda_a(b)=L_4(a,b)+T(a,b)$.
	By~\eqref{eq:T} and~\eqref{eq:gap}, it suffices to prove
	$\Lambda_a(b)\ge0$, with strict inequality when $a=4$.
	
	For $a\ge15$, \eqref{eq:T} gives $T(a,b)\ge b$. We have
	$8B_4(b)=8S_4(b)\le(b+2)^2$ by~\eqref{eq:S}, since
	$r(4-r)\le4$ for $r=b\bmod4$, and
	$10R_4(a)=10(a-1)+10U(a-1)\le a^2+13a-4$.
	As $W(C)=8$,
	\begin{align*}
		40\Lambda_a(b)
		&\ge 40\bigl(P(a+b+4)-P(a+5)-P(b+5)\bigr)-5(a+b)\\
		&\quad-5(a-1)(b+2)^2-4b(a^2+13a-4)+40(2a+2b+16)\\
		&=(a^2-12a+46)b-5a^2-10a+10.
	\end{align*}
	The terms in $b^2$ cancel since the coefficient of $b^2$ in
	$P(a+b+4)-P(b+5)$ is $\frac{a-1}{8}$.
	As $a^2-12a+46=(a-6)^2+10>0$ and $b\ge a$, we have
	$40\Lambda_a(b)\ge a^3-17a^2+36a+10$.
	For $a=15+t$, $t\ge0$, the latter equals
	$t^3+28t^2+201t+100>0$.
	
	Now let $4\le a\le14$. Since
	$\psi(x+4)-\psi(x)=\floor{\frac{(x+4)^2}{2}}$
	by~\eqref{eq:psi}, $S_4(b+4)-S_4(b)=b+4$ and
	$T(a,b+4)-T(a,b)=4-\ind{a=4}$ by~\eqref{eq:T},
	we obtain
	\begin{align*}
		\Lambda_a(b+4)-\Lambda_a(b)
		&=\floor{\frac{(a+b+8)^2}{2}}
		-\floor{\frac{(b+9)^2}{2}}
		-(a-1)(b+4)-4R_4(a)+8-\ind{a=4}\\
		&\ge\frac{a^2-2}{2}-4U(a-1)+8-\ind{a=4}\\
		&\ge\frac{(a-6)^2+10}{10}-\ind{a=4}>0.
	\end{align*}
	The first inequality uses
	$\floor{\frac{z^2}{2}}\ge\frac{z^2-1}{2}$
	for integers $z$, and the second uses
	$10U(a-1)\le a^2+3a+6$.
	
	\begin{table}[htbp]
		\centering
		\caption{The values of $R_4(a)$, $\eta_a$ and
			$\Lambda_a(a+j)$ for $0\le j\le3$.}\label{tab:four}
		\small\setlength{\tabcolsep}{6.8pt}
		\begin{tabular}{@{}lrrrrrrrrrrr@{}}
			\toprule
			$a$&4&5&6&7&8&9&10&11&12&13&14\\
			\midrule
			$R_4(a)$&6&8&11&13&16&19&22&26&29&33&37\\
			$\eta_a$&0&0&2&1&2&2&2&3&2&3&3\\
			\midrule
			$\Lambda_a(a)$&2&3&2&3&6&2&6&0&14&9&15\\
			$\Lambda_a(a+1)$&2&4&0&5&2&2&4&3&8&9&13\\
			$\Lambda_a(a+2)$&3&5&4&5&6&4&12&2&14&13&25\\
			$\Lambda_a(a+3)$&2&6&1&5&4&6&7&1&12&17&18\\
			\bottomrule
		\end{tabular}
	\end{table}
	
	It remains to check $b=a,a+1,a+2,a+3$, as in
	Table~\ref{tab:four}. For example, $S_4(7)=10$,
	$R_4(6)=11$ and $T(6,7)=10$, so
	\[
	\Lambda_6(7)=279-87-110-5\cdot10-7\cdot11
	+12+7+16+10=0.
	\]
	Thus $\Lambda_a(b)\ge0$, with equality only for
	$(a,b)=(6,7)$ and $(11,11)$. In both cases
	$\ind{a\ge5}=1$ in~\eqref{eq:gap}.
	Hence $W(G)<\psi(n)$ for either value of $\ell$,
	contrary to~\eqref{eq:ext}.
\end{proof}

By Claim~\ref{cl:side}, we may write $A=\{p,q\}$. Since $G[A]$ is
connected, $pq\in E(G)$. The common neighbours of $p,q$ are nonconsecutive
corners. Otherwise these four vertices induce a $K_4$, and one of
its triangular regions contains another vertex, giving a separating
triangle. Label the corners so that
\[
 Z=N(p)\cap N(q)=\{c_0,c_2\},\qquad D=(N(c_0)\cup N(c_2))\cap B.
\]
Among the cycles of length $\ell$ with $a=2$, choose $C$ to
minimize $|D|$. Each corner is adjacent to at least one of $p,q$,
and only those in $Z$ are adjacent to both. For $\ell=4$, six edges
join $A$ to $C$, so $\deg(p)+\deg(q)=8$. Since both degrees are at least
four, both equal four. Conversely, every $(4,4)$-edge gives
such a 4-cycle by~\eqref{eq:link}.

Considering $n$ modulo four in~\eqref{eq:S} and~\eqref{eq:psi}
gives the identities
\begin{equation}\label{eq:diff}
 \psi(n)-\psi(n-2)=2S_4(n-1),\qquad
 \psi(n)-\psi(n-1)=S_4(n-1)+
 \begin{cases}
 1,&n\text{ odd},\\[2pt]
 \displaystyle\floor{\frac{n-2}{4}},&n\text{ even}.
 \end{cases}
\end{equation}

\begin{claim}\label{cl:choice}
$\ell=4$ and $|D|=2$.
\end{claim}
\begin{proof}
First, $|D|\ge2$. Otherwise $c_0$ and $c_2$ have the same unique
neighbour in $B$. The faces in $D_B$ incident with the two cycle
edges at each of $c_0,c_2$ force this neighbour to be adjacent to
all corners. The resulting facial triangles fill $D_B$, contrary
to $b\ge n-7\ge3$.

Suppose that $\ell+|D|\ge7$. Replacing $p,q$ by $w=w_B$ gives
$H_B$. For $z\in V(D_B)$ put $t=d_G(z,C)$, so that $d_{H_B}(z,w)=t+1$.
We claim that
\begin{equation}\label{eq:point}
 d_G(z,p)+d_G(z,q)-d_{H_B}(z,w)\le 1+d_{H_B}(z,Z).
\end{equation}
If a closest corner to $z$ lies in $Z$, the first two distances
are both $t+1$ and $d_{H_B}(z,Z)=t$. Otherwise a closest corner
is adjacent to one of $p,q$, and the other vertex can be reached
via $pq$. The first two distances then sum to at most $2t+3$,
while $d_{H_B}(z,Z)=t+1$ since every corner outside $Z$ has a
neighbour in $Z$.

By isometry of $D_B$, summing~\eqref{eq:point} over $V(D_B)$ and
counting $pq$ separately gives
\[
 W(G)-W(H_B)\le 1+(n-2)+\sigma_{H_B}(Z)-d_{H_B}(w,Z)
              =n-2+\sigma_{H_B}(Z).
\]
The first level from $Z$ in $H_B$ is $\{w\}\cup(V(C)\setminus Z)\cup D$.
It has $\ell-1+|D|\ge6$ vertices. Subtracting one from each of the
$n-3$ positive distances leaves at most $n-9$ positive entries,
with at least four in each nonterminal positive level. Hence
$\sigma_{H_B}(Z)\le n-3+S_4(n-9)$. By induction and~\eqref{eq:ext},
\begin{align*}
 \psi(n)-\psi(n-1)&\le W(G)-W(H_B)\\
 &\le 2n-5+S_4(n-9)=S_4(n-1)+1,
\end{align*}
where the last equality follows by applying $S_4(m+4)=S_4(m)+m+4$
twice. For even $n\ge10$, this contradicts~\eqref{eq:diff}. For
odd $n$, equality holds throughout. In particular, $W(H_B)=\psi(n-1)$.
As $n-1\ge10$ is even, $H_B\cong X_{n-1}$ by induction.

Let $e,f$ be the two edges of $H_B$ in Lemma~\ref{lem:ends}.
Since $\deg_{H_B}(w)=\ell\in\{4,5\}$, we may assume $w\in A_e$.
Neither end of $f$ is adjacent to $w$, so both ends lie in $B$.
Replacing $w$ by $p,q$ leaves the neighbourhood of every vertex
of $B$ unchanged. Thus $f$ is still a $(4,4)$-edge in $G$, and
$C(f)$ is a nontrivial separating 4-cycle. This rules out $\ell=5$.

When $\ell=4$, $w$ is an end of $e$, so $w$ has no neighbour in
$A_f$. The two common neighbours of the ends of $f$ also lie in
$B$ and retain degree five in $G$. Each has two neighbours on $C(f)$,
two on the side containing $f$ and only one on the other side.
Thus $C(f)$ gives a set $D$ of size at most two, contrary to our
choice of $C$ since $|D|\ge3$.
\end{proof}

By Claim~\ref{cl:choice}, $\ell=4$ and $|D|=2$. Label $p,q$ so
that $pc_1,qc_3\in E(G)$. Suppose that $c_0,c_2$ have a common
neighbour $u$ in $B$. The path $c_0uc_2$ divides $D_B$ into two
quadrilateral discs. Each disc containing an interior vertex has a
chordless boundary, so both $c_0$ and $c_2$ have a neighbour in
its interior. Since $D$ contains only one vertex besides $u$, only
one disc can have interior vertices. In that disc the unique interior
neighbour of both $c_0$ and $c_2$ must be the third vertex of all
four boundary faces. These faces fill the disc, giving $b=2$,
contrary to $b=n-6\ge4$.

\begin{figure}[htbp]
\centering
\begin{tikzpicture}[scale=.72,line cap=round,line join=round,every node/.style={font=\small}]
 \coordinate (c1) at (0,2.3); \coordinate (c3) at (0,-2.3);
 \coordinate (u) at (-3.5,0); \coordinate (v) at (3.5,0);
 \coordinate (c0) at (-1.55,0); \coordinate (c2) at (1.55,0);
 \coordinate (p) at (0,.72); \coordinate (q) at (0,-.72);
 \draw (c1)--(u)--(c3)--(v)--cycle (c0)--(c1)--(c2)--(c3)--cycle (u)--(c0) (c2)--(v);
 \draw[very thick] (c0)--(p)--(c2)--(q)--cycle (p)--(q) (c1)--(p) (q)--(c3);
 \foreach \x/\pos/\lab in {c1/above/c_1,c3/below/c_3,u/left/u,v/right/v,c0/above left/c_0,c2/above right/c_2,p/above right/p,q/below right/q}
   {\fill (\x) circle (2.4pt);\node[\pos] at (\x) {$\lab$};}
 \draw[->,thick] (4.4,0)--(5.5,0);
 \begin{scope}[xshift=10cm]
 \coordinate (c1) at (0,2.3); \coordinate (c3) at (0,-2.3);
 \coordinate (u) at (-3.5,0); \coordinate (v) at (3.5,0);
 \coordinate (c0) at (-1.55,0); \coordinate (c2) at (1.55,0);
 \draw (c1)--(u)--(c3)--(v)--cycle (c0)--(c1)--(c2)--(c3)--cycle (u)--(c0) (c2)--(v);
 \draw[very thick] (c0)--(c2);
 \foreach \x/\pos/\lab in {c1/above/c_1,c3/below/c_3,u/left/u,v/right/v,c0/above left/c_0,c2/above right/c_2}
   {\fill (\x) circle (2.4pt);\node[\pos] at (\x) {$\lab$};}
 \end{scope}
\end{tikzpicture}
\caption{The reduction at $pq$. Both discs have boundary $C'=c_1uc_3vc_1$.
The thick edges on the left are replaced by $c_0c_2$ on the right.}\label{fig:delete}
\end{figure}
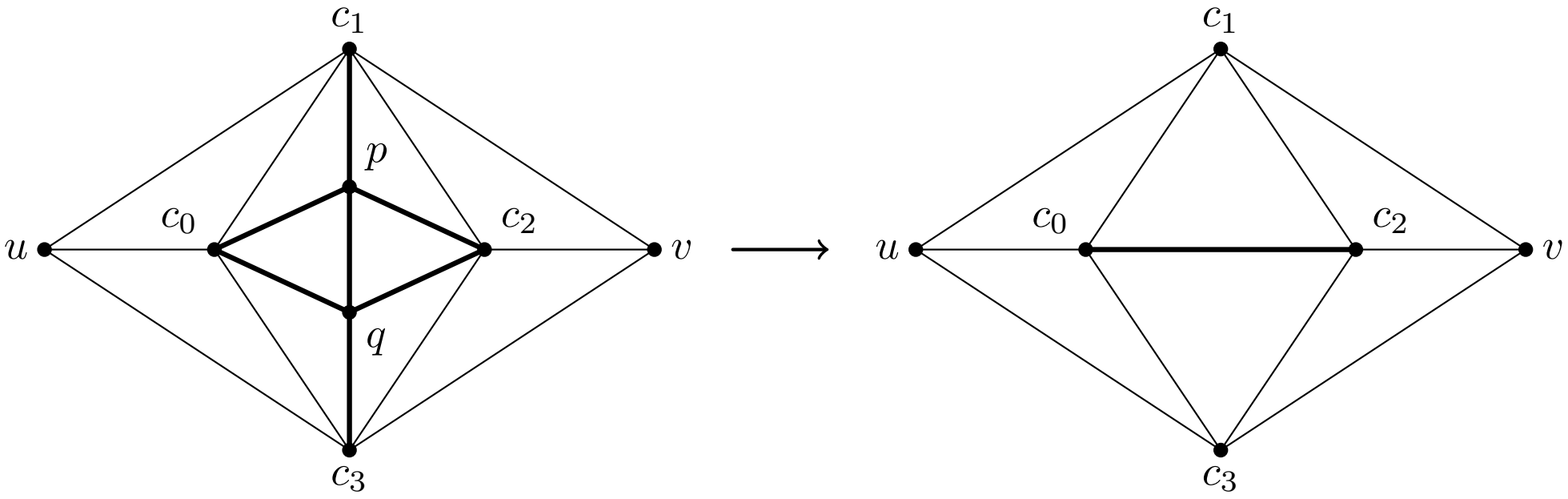

Thus $c_0$ and $c_2$ have exactly one neighbour each in $B$, say
$u$ and $v$, with $u\ne v$. The boundary faces give $uc_1,uc_3,vc_1,vc_3
\in E(G)$. Delete $p,q$ and add $c_0c_2$ as in Fig.~\ref{fig:delete}.
The resulting triangulation $H$ is 4-connected. Indeed, the only
remaining common neighbours of $c_0,c_2$ are $c_1,c_3$, so the only
new triangles are the two new faces. The new edge is a $(4,4)$-edge.

The four faces at $c_0,c_2$ in $D_B$, together with $D_A$, form
the disc on the left of Fig.~\ref{fig:delete}. The opposite disc
$D'$ has boundary $C'=c_1uc_3vc_1$ and $b-2\ge2$ interior vertices.
Thus $C'$ is separating and $D'$ is isometric in both $G$ and $H$.
In either graph the distances to $(c_1,u,c_3,v)$ are $(1,1,1,2)$
from $c_0$ and $(1,2,1,1)$ from $c_2$. Since every path from
$c_0$ or $c_2$ to $D'$ meets $C'$, all distances from these two
vertices to $D'$ are unchanged.

Of the surviving pairs, only $\{c_0,c_2\}$ changes distance, from
two to one. The pairs meeting $\{p,q\}$ contribute
$\sigma_G(p)+\sigma_G(q)-1$ to $W(G)$, since the sum of the two
statuses counts $pq$ twice. Hence the level bound and~\eqref{eq:diff}
give
\[
 W(G)-W(H)=\sigma_G(p)+\sigma_G(q)\le 2S_4(n-1)=\psi(n)-\psi(n-2).
\]
As $W(G)\ge\psi(n)$ and $W(H)\le\psi(n-2)$ by induction, equality
holds throughout. In particular,
\[
 W(H)=\psi(n-2),\qquad \sigma_G(p)=\sigma_G(q)=S_4(n-1).
\]

\Needspace{9\baselineskip}
We next determine the degrees in $H$ of the two common neighbours
of $c_0$ and $c_2$. Since $n-1\ge9$, the equality condition following
\eqref{eq:S} shows that the first nine positive distances from $p$
in nondecreasing order are four ones, four twos and a three. Hence
$|L_2(p)|=4$ and similarly $|L_2(q)|=4$. The vertices at distance
two from $p$ reached through $q,c_0,c_2$ are $c_3,u,v$. All others
are reached through $c_1$, so
\[
 L_2(p)=\{c_3,u,v\}\cup
 \bigl(N_H(c_1)\setminus\{c_0,c_2,u,v\}\bigr).
\]
The union is disjoint since $c_1c_3$ is not an edge. Therefore
$4=3+\deg_H(c_1)-4$, giving $\deg_H(c_1)=5$. Applying the same
argument to $q$ gives $\deg_H(c_3)=5$.

The graph $H$ and the edge $c_0c_2$ determine $G$ up to isomorphism.
To reverse the operation in Fig.~\ref{fig:delete}, delete $c_0c_2$,
insert the edge $pq$, join both $p$ and $q$ to $c_0,c_2$ and add
$pc_1,qc_3$. Interchanging $c_1$ and $c_3$ merely interchanges the
roles of $p$ and $q$. For $n\ge12$, induction yields $H\cong X_{n-2}$,
and all choices of a $(4,4)$-edge whose common neighbours have
degree five are equivalent under automorphisms by Lemma~\ref{lem:ends}.

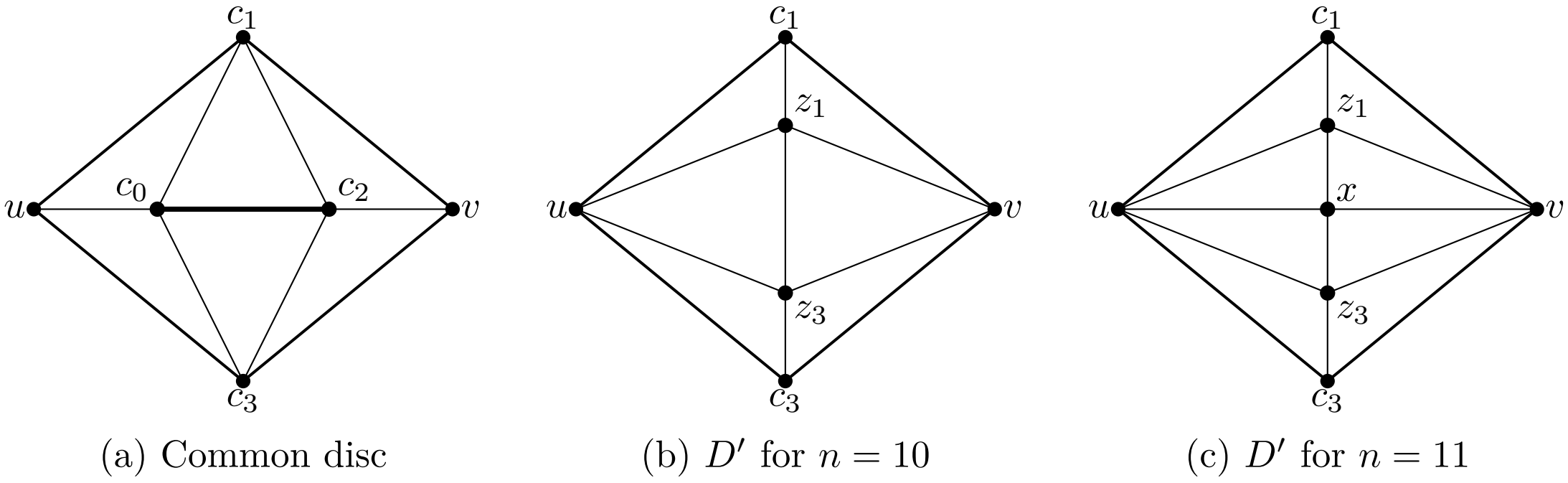
\begin{figure}[htbp]
\centering
\begin{tikzpicture}[x=.99cm,y=.99cm,line cap=round,line join=round,font=\small]
\foreach \offset/\kind in {0/1,5.05/2,10.1/3}{
 \begin{scope}[shift={(\offset,0)}]
 \coordinate (c1) at (0,1.60); \coordinate (c3) at (0,-1.60);
 \coordinate (u) at (-1.95,0); \coordinate (v) at (1.95,0);
 \draw[line width=.75pt] (c1)--(u)--(c3)--(v)--cycle;
 \foreach \z/\pos/\lab in {c1/above/c_1,c3/below/c_3,u/left/u,v/right/v}{
  \fill (\z) circle(1.9pt); \node[\pos,inner sep=2pt] at (\z) {$\lab$};}
 \ifnum\kind=1
   \coordinate (a) at (-.80,0); \coordinate (b) at (.80,0);
   \draw (u)--(a)--(c1)--(b)--(v) (a)--(c3)--(b);
   \draw[line width=1.35pt] (a)--(b);
   \fill (a) circle(2pt) (b) circle(2pt);
   \node[above left,inner sep=2pt] at (a) {$c_0$};
   \node[above right,inner sep=2pt] at (b) {$c_2$};
   \node at (0,-2.31) {(a) Common disc};
 \else
   \coordinate (z1) at (0,.78); \coordinate (z3) at (0,-.78);
   \draw (c1)--(z1)--(u)--(z3)--(c3) (z1)--(v)--(z3);
   \fill (z1) circle(2pt) (z3) circle(2pt);
   \node[above right,inner sep=2pt] at (z1) {$z_1$};
   \node[below right,inner sep=2pt] at (z3) {$z_3$};
   \ifnum\kind=2
     \draw (z1)--(z3);
     \node at (0,-2.31) {(b) $D'$ for $n=10$};
   \else
     \coordinate (x) at (0,0);
     \draw (u)--(x)--(v) (x)--(z3);
     \draw (x)--(z1);
     \fill (x) circle(2pt);
     \node[above right,inner sep=2pt] at (x) {$x$};
     \node at (0,-2.31) {(c) $D'$ for $n=11$};
   \fi
 \fi
 \end{scope}}
\end{tikzpicture}
\caption{The two discs of $H$ bounded by $C'$. The disc in (a) is joined to
the one in (b) for $n=10$ and to the one in (c) for $n=11$.}\label{fig:small}
\end{figure}

For $n=10,11$ we determine $D'$ directly. It has $n-8$ interior
vertices. For $i=1,3$, the four neighbours $u,v,c_0,c_2$ of $c_i$
in $H$ leave just one neighbour $z_i$ in the interior of $D'$.
The two boundary faces at $c_i$ force $z_i$ to be adjacent to $u,v$.
If $z_1=z_3$, the four faces fill $D'$, contrary to $n-8\ge2$.
Removing these faces leaves the quadrilateral $uz_1vz_3u$.
For $n=10$ it has no interior vertex, and its diagonal must be
$z_1z_3$, since $uv$ would be a chord of $C'$. For $n=11$ its
only interior vertex $x$ is adjacent to all four corners by the minimum
degree condition. Thus $H$ with the specified edge $c_0c_2$ is
determined up to isomorphism in both cases, as shown in
Fig.~\ref{fig:small}.

Thus, up to isomorphism, at most one 4-connected triangulation of
order $n$ satisfies~\eqref{eq:ext}. By Lemma~\ref{lem:attain}, $X_n$
is such a triangulation. Hence $G\cong X_n$.\qed

Since $W(T_n^4)=\psi(n)$ by~\cite[Eq.~(3)]{czabarka},
Theorem~\ref{thm:main} also gives $T_n^4\cong X_n$ for $n\ge10$.

\section*{Acknowledgments}
This work was supported by the National Natural Science Foundation of
China (12201634) and the Natural Science Foundation of Hunan Province
(2023JJ30070).

\section*{Declaration on the use of generative AI}
During the preparation of this manuscript, the authors used generative AI to assist in checking calculations
and revising the language and exposition. The authors reviewed and edited the AI-assisted material and
take full responsibility for the content of the manuscript.

\Needspace{16\baselineskip}

\pdfbookmark[1]{References}{bibliography}


\begin{thebibliography}{99}
\fontsize{9.5}{11.0}\selectfont\raggedright\setlength{\itemsep}{2pt}\setlength{\parsep}{0pt}
\bibitem{da}
A. Alochukwu, P. Dankelmann,
Wiener index in graphs with given minimum degree and maximum degree,
Discrete Math. Theor. Comput. Sci. 23 (1) (2021), article 11.
\bibitem{ad}
A. Alochukwu, P. Dankelmann, On Wiener index and average eccentricity of
graphs of girth at least 6 and $(C_4,C_5)$-free graphs,
Discrete Appl. Math. 330 (2023) 98--111.
\bibitem{bc}
A. Bickle, Z. Che, Wiener indices of maximal $k$-degenerate graphs,
Graphs Combin. 37 (2021) 581--589.
\bibitem{polymer}
D. Bonchev, E.J. Markel, A.H. Dekmezian,
Long chain branch polymer chain dimensions: application of topology to the Zimm--Stockmayer model,
Polymer 43 (2002) 203--222.
\bibitem{cambie}
S. Cambie, Extremal total distance of graphs of given radius I,
J. Graph Theory 97 (2021) 104--122.
\bibitem{che}
Z. Che, K.L. Collins, An upper bound on Wiener indices of maximal planar graphs,
Discrete Appl. Math. 258 (2019) 76--86.
\bibitem{cubic}
Y.-Z. Chen, X. Li, X.-D. Zhang, The extremal average distance of cubic graphs,
J. Graph Theory 103 (2023) 713--739.
\bibitem{czabarka}
\'E. Czabarka, P. Dankelmann, T. Olsen, L.A. Sz\'ekely,
Wiener index and remoteness in triangulations and quadrangulations,
Discrete Math. Theor. Comput. Sci. 23 (1) (2021), article 3.
\bibitem{packing}
P. Dankelmann, Average distance and generalised packing in graphs,
Discrete Math. 310 (2010) 2334--2344.
\bibitem{de}
P. Dankelmann, R.C. Entringer, Average distance, minimum degree, and spanning trees,
J. Graph Theory 33 (2000) 1--13.
\bibitem{edgeI}
P. Dankelmann, S. Mukwembi, H.C. Swart, Average distance and edge-connectivity I,
SIAM J. Discrete Math. 22 (2008) 92--101.
\bibitem{edgeII}
P. Dankelmann, S. Mukwembi, H.C. Swart, Average distance and edge-connectivity II,
SIAM J. Discrete Math. 21 (2008) 1035--1052.
\bibitem{dms}
P. Dankelmann, S. Mukwembi, H.C. Swart, Average distance and vertex-connectivity,
J. Graph Theory 62 (2009) 157--177.
\bibitem{radius}
K.C. Das, M.J. Nadjafi-Arani, On maximum Wiener index of trees and graphs with given radius,
J. Comb. Optim. 34 (2017) 574--587.
\bibitem{trees}
A.A. Dobrynin, R. Entringer, I. Gutman,
Wiener index of trees: theory and applications,
Acta Appl. Math. 66 (2001) 211--249.
\bibitem{fish}
M. Fischermann, A. Hoffmann, D. Rautenbach, L.A. Sz\'ekely, L. Volkmann,
Wiener index versus maximum degree in trees,
Discrete Appl. Math. 122 (2002) 127--137.
\bibitem{ghosh}
D. Ghosh, E. Gy\H ori, A. Paulos, N. Salia, O. Zamora,
The maximum Wiener index of maximal planar graphs,
J. Comb. Optim. 40 (2020) 1121--1135.
%\bibitem{gpx}
%E. Gy\H ori, A. Paulos, C. Xiao,
%Wiener index of quadrangulation graphs,
%Discrete Appl. Math. 289 (2021) 262--269.
\bibitem{aspects}
M. Knor, R. \v{S}krekovski, A. Tepeh, Mathematical aspects of Wiener index,
Ars Math. Contemp. 11 (2016) 327--352.
\bibitem{topics}
M. Knor, R. \v{S}krekovski, A. Tepeh, Selected topics on Wiener index,
Ars Math. Contemp. 24 (2024), article P4.07.
\bibitem{mohar}
B. Mohar, C. Thomassen,
Graphs on Surfaces, Johns Hopkins University Press, Baltimore, 2001.
\bibitem{muk}
S. Mukwembi, Average distance, minimum degree, and irregularity index,
Discrete Math. 347 (2024) 113671.
\bibitem{wiener}
H. Wiener, Structural determination of paraffin boiling points,
J. Am. Chem. Soc. 69 (1947) 17--20.
\bibitem{routing}
B.Y. Wu, G. Lancia, V. Bafna, K.-M. Chao, R. Ravi, C.Y. Tang,
A polynomial-time approximation scheme for minimum routing cost spanning trees,
SIAM J. Comput. 29 (1999) 761--778.
\end{thebibliography}
\end{document}